\documentclass[11pt,a4paper]{article}
\usepackage[T1]{fontenc}
\usepackage{lmodern,amsmath,amssymb,amsthm,microtype}
\usepackage[margin=28mm,top=25mm,bottom=25mm]{geometry}
\usepackage[unicode,hidelinks,hyperfootnotes=false,pdftitle={Zagier's central period conjecture and determination of eigenforms by fixed quadratic twists},pdfauthor={Seokho Jin}]{hyperref}
\newtheorem{theorem}{Theorem}
\newtheorem{lemma}[theorem]{Lemma}
\newcommand{\Z}{\mathbb Z}
\newcommand{\F}{\mathbb F}
\newcommand{\SL}{\mathrm{SL}}
\newcommand{\OO}{\mathcal O}
\newcommand{\D}{\mathcal D}
\newcommand{\T}{\mathcal T}
\newcommand{\bff}{b_{f'}}
\newcommand{\Q}{\mathbb Q}
\title{\vspace{-15pt}Zagier's central period conjecture and determination\\of eigenforms by fixed quadratic twists}
\author{Seokho Jin}
\date{}
\begin{document}
\maketitle
{\renewcommand{\thefootnote}{}\footnotetext{\setlength{\parindent}{0pt}\setlength{\parskip}{3pt}\hspace*{-1.8em}%
Department of Mathematics, Chung-Ang University,\newline 84 Heukseok-ro, Dongjak-gu, Seoul 06974, Republic of Korea\par
School of Mathematics, Korea Institute for Advanced Study,\newline 85 Hoegiro, Dongdaemun-gu, Seoul 02455, Republic of Korea\par
\textit{Corresponding author.} \href{mailto:archimed@cau.ac.kr}{archimed@cau.ac.kr}\par
\par
\medskip\textit{Funding.} The author was supported by the National Research Foundation of Korea (NRF) grant funded by the Korea government (MSIT) (No. RS-2026-25601245).}}
\vspace{-19pt}
\begin{abstract}
Let $f=\sum_{n\geq1}a_f(n)q^n$ be a normalized cuspidal Hecke eigenform
of level one and weight $2w$. We prove Zagier's conjecture that the
central period of $f$ is nonzero when $w$ is even. More precisely,
we show that $L(f,w)>0$. We also specify three quadratic twists whose
central values are positive for every such eigenform: those of
discriminants $5,13,29$ for even $w$ and $-3,-11,-19$ for odd $w$.
If the parity of $w$ is given, the ratios of the second and third
central values to the first determine both $w$ and $f$.
If $d_0,d_1,d_2$ are the three conductors in this order, multiplying
these ratios by $\sqrt{d_0/d_1}$ and $\sqrt{d_0/d_2}$, respectively,
gives two elements that generate the Hecke field of $f$.
For two forms with weights $2w$ and $2w'$, where $w\equiv w'\pmod2$,
we compare the two central-value ratios under a common $2$-adic embedding.
The minimum valuation of their differences is one more than the
infimum of the valuations of the differences
$n^{-w}a_f(n)-n^{-w'}a_{f'}(n)$ over positive odd $n$, with the
valuation normalized by $v(2)=1$. This infimum is attained at $n=3$ or $5$.
The proof uses the reduction modulo a prime above $2$ of Fourier series
supported on individual residue classes of half-integral weight Fourier
coefficients.
\end{abstract}
\section{Introduction}
Let $f=\sum_{n\ge1}a_f(n)q^n$ be a normalized Hecke eigenform in
$S_{2w}(\SL_2(\Z))$, where $a_f(1)=1$ and $q=e^{2\pi iz}$.
The $L$-function of $f$ is given by
\[
 L(f,s)=\sum_{n\ge1}\frac{a_f(n)}{n^s},\qquad
 \operatorname{Re}s>w+\frac12.
\]
The central period of $f$ is given by
\[
 \int_0^{i\infty} f(z)z^{w-1}\,dz
       = i^w(2\pi)^{-w}\Gamma(w)L(f,w).
\]
The functional equation has sign $(-1)^w$, so the central period
vanishes when $w$ is odd. When $w$ is even, Zagier conjectured that
it is always nonzero; see Popa \cite[Remark 6.3]{P}.
A corresponding nonvanishing conjecture for quadratic twists is discussed
by Kayath et al.\ \cite[\S~7]{KLNNX}.
\begin{theorem}\label{main}
For every even $w$ and every such $f$, one has $L(f,w)>0$.
\end{theorem}
If the normalized eigenforms in each weight form a single Galois orbit,
then Zagier's conjecture follows, as explained by Popa
\cite[Remark 6.3]{P}. Unconditional results in the weight aspect have
established nonvanishing for subsets of eigenforms.
Balkanova and Frolenkov \cite[Theorem 1.1]{BF} showed that, as $w$
tends to infinity through even integers, a proportion at least
$1/5-o(1)$ of the eigenforms satisfy
\[
 L(f,w)\ge(\log w)^{-2}.
\]
More recently, Takloo-Bighash \cite[Corollary 1.2]{TB} proved that,
for any prescribed positive integer, every sufficiently large weight
divisible by four contains at least that many eigenforms with nonzero
central values. Neither result excludes the existence of eigenforms
with zero central value in arbitrarily large weights.
Theorem~\ref{main} excludes every such zero, although it gives no
quantitative lower bound for $L(f,w)$.

We next consider the central values of quadratic twists of $f$.
The argument used to prove Theorem~\ref{main} also gives nonvanishing
for certain twists. We study whether these values determine the eigenform.

Luo and Ramakrishnan \cite[Theorem B]{LR} proved that two normalized
newforms of trivial character coincide if their twisted central values
are proportional, with a common nonzero factor, for all but finitely
many primitive quadratic characters of conductor prime to both levels.
Their weights and levels may differ.
Munshi \cite{Mun} subsequently obtained an effective determination
theorem using real characters.

At level one, we show that three discriminants, chosen independently
of the weight, suffice for determination once the parity of $w$ is fixed.
We also obtain a formula relating congruences between central-value ratios
to congruences between Fourier coefficients.

Put $\epsilon_w=(-1)^w$, and let $K_f=\Q(a_f(n):n\ge1)$ be the Hecke field of $f$.
For a fundamental discriminant $D$, including $D=1$, let $\chi_D$ denote
the Kronecker character.
The functional equation of the twisted $L$-function has sign
$\epsilon_w\operatorname{sgn}D$. Thus we consider discriminants satisfying $\epsilon_w D>0$.
For a positive odd squarefree integer $m$, put
\[
 D_m=(-1)^{(m-1)/2}m,\qquad L_f(m)=L(f\otimes\chi_{D_m},w).
\]
If $m\equiv \epsilon_w\pmod4$, then $D_m=\epsilon_w m$ and the functional equation
has sign $+1$.

To relate the central values to Fourier coefficients, we use the level-one
Shimura correspondence \cite[pp.~176--177]{KZ}. Since $f\ne0$, we have $w\ge6$.
Choose a nonzero eigenform
\[
 g=\sum_{n\ge1}c(n)q^n\in S^+_{w+1/2}(4)
\]
corresponding to $f$, with coefficients in the totally real field $K_f$.
The plus space consists of cusp forms of weight $w+1/2$
on $\Gamma_0(4)$ with the $(2w+1)$-st power of the theta multiplier,
whose coefficients vanish unless $n\equiv0,\epsilon_w\bmod4$.

For a fundamental discriminant $D$ with $\epsilon_w D>0$, Kohnen and Zagier
\cite[pp.~176--177, (2) and Theorem 1]{KZ} give
\begin{equation}\label{KZ}
 c(|D|b^2)=c(|D|)\sum_{d\mid b}\mu(d)\chi_D(d)d^{w-1}a_f(b/d),
 \qquad b\ge1,
\end{equation}
where $\mu$ is the M\"obius function. They also give
\begin{equation}\label{center}
 \frac{|c(|D|)|^2}{\langle g,g\rangle}
 =\frac{(w-1)!}{\pi^w}|D|^{w-1/2}
      \frac{L(f\otimes\chi_D,w)}{\langle f,f\rangle}.
\end{equation}
Here the Petersson inner products are normalized by the indices of the
respective groups in $\SL_2(\Z)$.

For even $w$, Theorem~\ref{main} and \eqref{center} imply that $c(1)\ne0$.
Hence the Shimura lift $S_1$ of index $1$ is an isomorphism from
$S^+_{w+1/2}(4)$ to $S_{2w}(\SL_2(\Z))$, since it sends each corresponding
eigenform $g$ to $c(1)f$ \cite[(6.1) and Remark 6.3]{P}.

For positive odd squarefree integers $r,m\equiv \epsilon_w\pmod4$ with
$L_f(r)\ne0$, define
\[
 P_f(m)=\frac{L_f(m)}{L_f(r)},\qquad
 T_f(m)=\sqrt{\frac rm}P_f(m),
\]
where the square root is positive.
Since the coefficients of $g$ lie in $K_f$, equation \eqref{center} gives
\[
 T_f(m)=\left(\frac rm\right)^w\frac{c(m)^2}{c(r)^2}\in K_f.
\]
In particular, $P_f(m)$ is algebraic.

Let $\delta$ be the reduction modulo two of the modular discriminant
$\Delta$. As shown in Section 3, for each $r\in\{1,3,5,7\}$ with
$r\equiv \epsilon_w\pmod4$, the coefficient $c(r)$ is nonzero, and the Fourier
series supported on $r\bmod8$, divided by $c(r)$, reduces to $\delta^r$
at every prime above $2$.
The choice $r=1$ suffices for Theorem~\ref{main}, but $\delta$ is supported
on odd squares and therefore has no nonzero coefficients at squarefree
indices greater than one.
We take $r=5$ for even $w$ and $r=3$ for odd $w$, and choose the
following two further indices in the same residue class:
\[
\begin{array}{c|ccc|c}
 &r&m_1&m_2&(D_r,D_{m_1},D_{m_2})\\ \hline
 w\text{ even}&5&13&29&(5,13,29)\\
 w\text{ odd}&3&11&19&(-3,-11,-19)
\end{array}
\]
The coefficients of $\delta^r$ at $m_1$ and $m_2$ are both one.
This ensures the nonvanishing of $L_f(m_1)$ and $L_f(m_2)$.
The indices are also chosen so that the two-by-two coefficient matrix in
Section 5 is invertible. This second condition allows us to detect changes
in the normalized Hecke eigenvalues at $3$ and $5$ from the two ratios.

To compare forms of different weights, put
\[
 A_f(n)=n^{-w}a_f(n)
\]
for positive odd $n$. With this normalization the Hecke recurrence
at odd primes is independent of the weight; for example,
\[
 A_f(p^2)=A_f(p)^2-p^{-1}.
\]
When comparing two forms, we use a common embedding of their coefficient
fields and the square roots occurring in the ratios into
$\overline{\Q}_2$. Let $v$ denote the $2$-adic valuation, normalized
by $v(2)=1$, with $v(0)=+\infty$.

\begin{theorem}\label{twists}
Let $f$ be a normalized cuspidal Hecke eigenform of level one and weight
$2w$, and choose $r,m_1,m_2$ from the row corresponding to the parity of $w$.
Then
\[
 L_f(r)>0,\qquad L_f(m_1)>0,\qquad L_f(m_2)>0.
\]
If the parity of $w$ is given, the two ratios $P_f(m_1)$ and $P_f(m_2)$
determine both $w$ and $f$. Moreover,
\[
 K_f=\Q(T_f(m_1),T_f(m_2)).
\]
For any two such forms $f,f'$ of weights $2w,2w'$ with $w'\equiv w\pmod2$,
and for any common embedding
\[
 K_fK_{f'}\bigl(\sqrt{r/m_1},\sqrt{r/m_2}\bigr)
 \hookrightarrow\overline{\Q}_2,
\]
one has
\begin{align*}
 &\min_{i=1,2}v(P_f(m_i)-P_{f'}(m_i))\\
 &\quad=\min_{i=1,2}v(T_f(m_i)-T_{f'}(m_i))\\
 &\quad=1+\min_{p=3,5}v(A_f(p)-A_{f'}(p))\\
 &\quad=1+\inf_{\substack{n\ge1\\2\nmid n}}
 v(A_f(n)-A_{f'}(n)).
\end{align*}
\end{theorem}
The valuation formula shows that equality of the two central-value
ratios is equivalent to
\[
 A_f(n)=A_{f'}(n)
\]
for every positive odd $n$.
In Section 6 we show that these equalities imply $w=w'$ and $f=f'$.

If the parity of $w$ is not given, the six central values corresponding
to the discriminants in the table determine both $w$ and $f$.
The three values in one row are positive, while those in the other row
vanish by the functional equation.
Thus the parity can be determined first, and Theorem~\ref{twists} then applies.

The normalization in $T_f(m)$ agrees with the Gauss-sum normalization
used by Luo and Ramakrishnan \cite[Theorem C]{LR}. Within either row,
the quotient of the quadratic Gauss sums for $D_r$ and $D_m$ is
$\sqrt{r/m}$. Thus, at level one, two fixed normalized ratios generate
the Hecke field.
A different field-generation result using cyclotomic characters of
sufficiently large prime-power conductor was obtained by Blomer,
Burungale, Michel and Min \cite{BBMM}.

For Sections 2 and 3, let $r$ be either element of $\{1,3,5,7\}$
satisfying $r\equiv\epsilon_w\pmod4$, and put
\[
 G_r=\sum_{\substack{n\ge1\\n\equiv r\pmod8}}c(n)q^n.
\]
In Section 2 we prove that $G_r\ne0$.
In Section 3 we normalize each $G_r$ separately at a prime above $2$,
since a normalization of $g$ need not give a nonzero reduction in
every residue class. The Hecke equations at $3$ and $5$, together with
the support of the series, determine its reduction up to a scalar.
This gives $c(r)\ne0$ and
\[
 \overline{G_r/c(r)}=\delta^r,
\]
where the bar denotes reduction at the chosen prime above $2$.
By \eqref{center}, the case $r=1$ proves Theorem~\ref{main}, and the
cases $r=3,5$ give the positivity assertions in Theorem~\ref{twists}.

To prove the remaining assertions in Theorem~\ref{twists}, we compare
the normalized series $G_r/c(r)$ attached to two possibly different
weights. Suppose $w\ge w'$.
The formula for $T_f(m)$ shows that we should multiply the $n$-th
coefficient of the series of lower weight by $(n/r)^{(w-w')/2}$.
This also brings the two Hecke equations to the same weight.

This multiplication is achieved by repeated differentiation.
However, the differentiated series need not be modular.
In Section 4 we replace it by a modular form with the same Fourier
coefficients modulo a sufficiently high power of $2$.
We then use Frobenius and repeated application of $U_2$ to pass to
forms of integral weight and level $2$.
This shows that if the difference of the two series, divided by a nonzero
scalar, has integral coefficients at the chosen prime, its reduction
is a finite linear combination of odd powers of $\delta$.

In Section 5 we show that the minimum valuation of the coefficients of
this difference equals
\[
 \min_{p=3,5}v(A_f(p)-A_{f'}(p)).
\]
An invertible $2\times2$ coefficient matrix shows that this minimum
is attained at $m_1$ or $m_2$.
Factoring the differences of squares gives the additional $1$ in the
valuation formula.
The Hecke equations at odd primes and the Hecke recurrence give the
last equality in Theorem~\ref{twists}.

In Section 6 we complete the proof of the determination assertion.
The field-generation assertion then follows by Galois conjugation.

In Section 7 we consider a weight-dependent normalization of the
central-value ratios.
With one additional ratio, we obtain a valuation formula involving
$a_f(3)-a_{f'}(3)$, $a_f(5)-a_{f'}(5)$, and $w-w'$.

\section{Existence of a coefficient in the progression}
\begin{lemma}\label{odd}
Let $r\in\{1,3,5,7\}$ satisfy $r\equiv \epsilon_w\bmod4$.
Then $G_r\ne0$.
\end{lemma}
\begin{proof}
Suppose that one of the two possible residue classes of odd indices
contains no nonzero coefficient of $g$.
We show that this forces an impossible value of the Hecke eigenvalue $a_f(2)$.
Put $\kappa=w+1/2$, $\alpha=i^{\epsilon_w}$ and
\[
 F_0(z)=\sum_{n\ge1}c(4n)q^n,\quad
 F_1(z)=\sum_{n\ge1,\ n\ {\rm odd}}c(n)q^{n/4},\quad
 F=\binom{F_0}{F_1}.
\]
Thus $F_0(z)+F_1(z)=g(z/4)$. With $\lambda=(1-\alpha)/2$ the transformation
laws are
\begin{equation}\label{ST}
 F(z+1)=\begin{pmatrix}1&0\\0&\alpha\end{pmatrix}F(z),\qquad
 F(-1/z)=\lambda z^\kappa
     \begin{pmatrix}1&1\\1&-1\end{pmatrix}F(z).
\end{equation}
The translation formula follows from the support of the two series.
To obtain the inversion formula, apply
\[
 \begin{pmatrix}1&0\\4&1\end{pmatrix},
 \qquad
 \begin{pmatrix}-1&0\\4&-1\end{pmatrix}
\]
to $(z-1)/4$ and $(z+1)/4$, respectively.
Their images are $(1-1/z)/4$ and $(-1-1/z)/4$.
The corresponding automorphy factors, using principal powers, are
$z^\kappa$ and $i^{-(2w+1)}z^\kappa=-\alpha z^\kappa$. Hence
\[
\begin{aligned}
 z^{-\kappa}(F_0+\alpha F_1)(-1/z)&=F_0(z)-\alpha F_1(z),\\
 z^{-\kappa}(F_0-\alpha F_1)(-1/z)&=-\alpha(F_0(z)+\alpha F_1(z)).
\end{aligned}
\]
Solving gives \eqref{ST}. If $F_1$ were identically zero, the second
component of the inversion formula would force $F_0=0$, contrary to
$g\ne0$.

Put $u=(z-2)/4$ and $u'=-1/u-2$. Then
\[
 -1/u'=1/2-1/z,\qquad uu'=-z/2.
\]
Since $u,u'$ lie in the upper half-plane, their principal powers satisfy
\[
 u^\kappa(u')^\kappa=e^{\pi i\kappa}(z/2)^\kappa.
\]
Applying inversion, translation by $-2$, and inversion again in \eqref{ST},
and using $2\lambda^2e^{\pi i\kappa}=1$, gives
\[
 F(1/2-1/z)=(z/2)^\kappa
 \binom{F_1((z-2)/4)}{F_0((z-2)/4)} .
\]
If $G_r=0$, all nonzero odd coefficients have indices in the other
class $\ell\bmod8$. Thus $F_1(z+1/2)=e^{\pi i\ell/4}F_1(z)$.
Put $\varepsilon=1$ for $\ell=1,7$ and $\varepsilon=-1$ for $\ell=3,5$.
Using the second component of the transformation formula for
$F(1/2-1/z)$ and the identity for $F_1(z+1/2)$, we obtain
\[
\begin{aligned}
 (z/2)^\kappa F_0((z-2)/4)
 &=F_1(1/2-1/z)\\
 &=e^{\pi i\ell/4}\lambda z^\kappa(F_0(z)-F_1(z)).
\end{aligned}
\]
Since $\ell\equiv \epsilon_w\bmod4$, we have
$2^\kappa e^{\pi i\ell/4}\lambda=\varepsilon2^w$. Hence
\[
 F_0((z-2)/4)=\varepsilon2^w(F_0(z)-F_1(z)).
\]
The coefficient of $q^{n/4}$ on the left is $(-1)^n c(4n)$ and in
$F_0-F_1$ it is $(-1)^n c(n)$. Consequently
$c(4n)=\varepsilon2^w c(n)$.

Since $F_1\ne0$, choose an odd index $n$ with $c(n)\ne0$.
Write $n=mb^2$, with $m$ squarefree. Since $b$ is odd,
$b^2\equiv1\bmod8$, and hence $m\equiv\ell\bmod8$.
Formula \eqref{KZ} implies $c(m)\ne0$. We have $D_m=\epsilon_w m$ and
$\chi_{D_m}(2)=\varepsilon$, so \eqref{KZ} with multiplier $2$ gives
\[
 \varepsilon 2^w=c(4m)/c(m)=a_f(2)-\varepsilon 2^{w-1},\qquad
 a_f(2)=3\varepsilon 2^{w-1}.
\]
This equality contradicts the strict triangle inequality for $T_2$.
Indeed, with the determinant factor in the weight $2w$ slash action,
$2^{1-w}T_2 f$ is the sum of the three translates by
\[
 \begin{pmatrix}2&0\\0&1\end{pmatrix},\qquad
 \begin{pmatrix}1&0\\0&2\end{pmatrix},\qquad
 \begin{pmatrix}1&1\\0&2\end{pmatrix}.
\]
The three translates have the same normalized Petersson norm on
$\Gamma(2)$ as $f$. Conjugation by each matrix maps $\Gamma(2)$ into
$\SL_2(\Z)$ with unchanged covolume, and the equality of norms follows
by change of variables. The first two translates have different initial
exponents $2$ and $1/2$, so they are not proportional.
Writing $\|\cdot\|_{\Gamma(2)}$ for the normalized Petersson norm,
the strict triangle inequality therefore gives
\[
 2^{1-w}|a_f(2)|\,\|f\|_{\Gamma(2)}<3\|f\|_{\Gamma(2)}.
\]
This contradicts $a_f(2)=3\varepsilon2^{w-1}$. Hence $G_r\ne0$.
\end{proof}

\section{Reduction of the progression}
Fix an embedding of $K_f$ into $\overline{\Q}_2$, and work in a finite
extension of $\Q_2$ containing its image. When two forms are compared,
we use a common extension containing all the algebraic quantities under
consideration. Let $\OO$ be its valuation ring, $\mathfrak p$ its maximal
ideal, and $k=\OO/\mathfrak p$ its residue field. A bar denotes reduction
modulo $\mathfrak p$, taken coefficientwise for Fourier series. Write
\[
 \Delta(q)=q\prod_{n\ge1}(1-q^n)^{24}
\]
for the modular discriminant, so that
$\delta=\Delta\bmod2\in\F_2[[q]]\subset k[[q]]$, and put
\[
 \theta(q)=\sum_{j\in\Z}q^{j^2},\qquad
 B(q)=\sum_{j>0,\ j\ {\rm odd}}q^{j^2}.
\]
Jacobi's identity gives
\[
 \prod_{n\ge1}(1-q^n)^3
 =\sum_{j\ge0}(-1)^j(2j+1)q^{j(j+1)/2}.
\]
Taking the eighth power, multiplying by $q$, and reducing modulo two gives
\[
 \delta=\sum_{j>0,\ j\ {\rm odd}}q^{j^2}=\overline B
\]
(see also \cite[\S~1]{NS}). Let
\[
 \mathcal F=\operatorname{span}_k\{\delta,\delta^3,\delta^5,\ldots\},
\]
where the span consists of finite linear combinations.
The Hecke action on this space is known explicitly by the work of Nicolas
and Serre \cite{NS}. To apply their result, we first show that a suitable
normalization of $G_r$ reduces to an element of $\mathcal F$.
\begin{lemma}\label{norm}
Let $N=2w+1$, and let $u\in\{1,3\}$ satisfy $u\equiv \epsilon_w\bmod4$.
Put $C=\theta(q^{16})$ and $J=B(q^4)$.
Then $G_r$ lies in the $K_f$-linear span of
\begin{equation}\label{basis}
 B^u C^{N-u-j}J^j,\qquad 0\le j\le N-u,\qquad u+4j\equiv r\bmod8.
\end{equation}
Moreover, every linear combination of these monomials over the chosen
$2$-adic field whose Fourier coefficients lie in $\OO$ reduces to an
element of $\mathcal F$.
\end{lemma}
\begin{proof}
Put $A=\theta(q^4)$. The series $A$ and
$2B=\theta-A$ have the same theta multiplier on $\Gamma_0(16)$:
in the transformation law for $\theta(4z)$ the lower left entry
is divided by four, which does not change the symbol for odd lower
right entry. Both are holomorphic at all cusps.
Since the monomials $A^{N-j}B^j$, $0\le j\le N$, have initial terms
$q^j$ with coefficient one, we can subtract their $K_f$-linear combination
from $g$ so that the remainder vanishes to order at least $N+1$ at infinity.
If the remainder were nonzero, its fourth power would have weight $2N$,
trivial character and order at least $4N+4$. This exceeds the valence bound
$2N[\SL_2(\Z):\Gamma_0(16)]/12=4N$. Hence the remainder is zero, and
$g$ is a homogeneous polynomial of degree $N$ in $A,B$ over $K_f$.

We use the two identities
\[
                  A=C+2J,\qquad B^4=JC(C^2+4J^2).
\]
For the second, the map $(x,y)\mapsto((x+y)/2,(x-y)/2)$ takes pairs
of odd integers bijectively to pairs of opposite parity. Thus
\[
 4B(q)^2
 =\sum_{\substack{x,y\in\Z\\x,y\ {\rm odd}}}q^{x^2+y^2}
 =4B(q^2)\theta(q^8).
\]
Substituting $q^2$ gives $B(q^2)^2=JC$. The map $(x,y)\mapsto(x+y,x-y)$ has image the
pairs of equal parity, so $\theta(q^8)^2=C^2+4J^2$.

Since $A$ is supported on multiples of four and $B$ on $1\bmod8$,
only monomials with exponent $j\equiv u\bmod4$ of $B$ can contribute to
the odd residue class $r$. Writing $j=u+4\ell$, such a monomial becomes
\[
 B^u A^{N-u-4\ell}(B^4)^\ell.
\]
Substituting $A=C+2J$ and $B^4=JC(C^2+4J^2)$ expresses it as $B^u$
times a homogeneous polynomial of degree $N-u$ in $C,J$.
Since the supports of $B,C,J$ lie in $1,0,4\bmod8$, respectively,
retaining the terms supported on $r\bmod8$ gives the monomials in \eqref{basis}.
Their initial terms $q^{u+4j}$ are distinct and have coefficient one.
Thus successive comparison of initial coefficients shows that an integral
series in their span has integral coordinates. Reducing the monomials
gives $\delta^{u+4j}$, since $\overline C=1$ and $\overline J=\delta^4$.
\end{proof}

\begin{proof}[Normalization and proof of Theorem~\ref{main}]
By Lemma~\ref{odd}, $G_r\ne0$. Choose a nonzero coordinate $\rho$ of
$G_r$ of minimum valuation in the basis of Lemma~\ref{norm}.
Then $G_r/\rho$ has integral coordinates, at least one of which is a unit.
Since the reduced monomials have distinct initial terms,
$P=\overline{G_r/\rho}\in\mathcal F$ is nonzero.
For any odd prime $p$ and $n\equiv r\bmod8$ the
half-integral weight Hecke equation reads
\[
 c(p^2n)+\left(\frac{\epsilon_w n}p\right)p^{w-1}c(n)+p^{2w-1}c(n/p^2)=a_f(p)c(n),
\]
with zero at nonintegral or nonpositive indices.
To see the coefficient equation directly from \eqref{KZ}, write
$n=mp^{2j}b_0^2$, with $m$ squarefree and $p\nmid b_0$. Then $D_m=\epsilon_w m$.
By multiplicativity, \eqref{KZ} gives
\[
 c(mp^{2j}b_0^2)=c(mb_0^2)
 \bigl(a_f(p^j)-\chi_{\epsilon_w m}(p)p^{w-1}a_f(p^{j-1})\bigr),
\]
where $a_f(p^{-1})=0$. For $j=0$, this gives the coefficient equation
directly. For $j\ge1$, it gives the same equation by the Hecke recurrence
for $a_f(p^j)$, since the Legendre symbol in the middle term is zero.
The eigenvalues $a_f(p)$ are algebraic integers. Since
$p^2\equiv1\bmod8$, we can divide throughout by $\rho$ and reduce
within the progression. For $P_n=[q^n]P$ this gives
\[
 P_{p^2n}+\mathbf1_{p\nmid n}P_n+P_{n/p^2}=\overline{a_f(p)}P_n .
\]
Both sides vanish outside the progression. The left side is precisely
$(t_p^2 P)_n$ for the ordinary Hecke operator in characteristic two,
$(t_p P)_n=P_{pn}+P_{n/p}$. When $p\mid n$ the two copies of $P_n$
in its square cancel.

By Nicolas and Serre \cite[Theorem 6.1 and the following examples]{NS},
$\mathcal F$ has a basis $m(a,b)$ indexed by nonnegative integers,
on which $t_3,t_5$ lower the respective indices by one and give zero
at the boundary. Their result over $\F_2$ extends to $k$ by scalars.
Both operators are locally nilpotent. Thus the eigenvalues of their
squares on $P\ne0$ vanish, and
\[
 P\in\ker t_3^2\cap\ker t_5^2
   =\langle m(0,0),m(1,0),m(0,1),m(1,1)\rangle
   =\langle\delta,\delta^3,\delta^5,\delta^7\rangle .
\]
These four powers have disjoint supports modulo eight.
Since $P$ is supported on $r\bmod8$, we have $P=\gamma\delta^r$ for
some $\gamma\ne0$. The coefficient of $q^r$ in $\delta^r$ is one.
Hence $c(r)/\rho$ is a unit, and division by $c(r)$ gives
\begin{equation}\label{normalized}
 b_f=G_r/c(r)\in\OO[[q]],\qquad \overline{b_f}=\delta^r.
\end{equation}
Taking $r=1$ for even $w$ proves Theorem~\ref{main} by \eqref{center}.
\end{proof}

\section{Matching the weights before reduction}
We now prove Theorem~\ref{twists}. From this point on, $r=5$ for even $w$
and $r=3$ for odd $w$. Write $b_f(n)=[q^n]b_f$ with $b_f$ as in
\eqref{normalized}. Since $c(r)\ne0$, we have $L_f(r)>0$.
By \eqref{center},
\begin{equation}\label{square}
 T_f(m)=(r/m)^w b_f(m)^2
\end{equation}
for positive squarefree $m\equiv r\bmod8$.
To show that the other two central values are positive, we use
\[
 \delta^3=\delta(q)\delta(q^2),\qquad
 \delta^5=\delta(q)\delta(q^4).
\]
Thus their coefficients count, modulo two, representations by $a^2+2b^2$
and $a^2+4b^2$, respectively, with $a,b$ positive and odd.
For $r=5$ the positive odd solutions of $a^2+4b^2=13,29$ are
$(3,1),(5,1)$ respectively. For $r=3$ those of $a^2+2b^2=11,19$ are
$(3,1),(1,3)$. In each case the representation is unique. Hence
$b_f(m_1)$ and $b_f(m_2)$ are units, and \eqref{center} implies
$L_f(m_1)>0$ and $L_f(m_2)>0$.
This proves the positivity assertions in Theorem~\ref{twists}.

To prove the valuation formula, let $f,f'$ have weights $2w,2w'$ with
$w\equiv w'\pmod2$.
Interchanging them if necessary, put $h=w-w'\ge0$ and $t=h/2$.
To compare $T_f(m)$ and $T_{f'}(m)$, rewrite \eqref{square} as
\[
 T_f(m)-T_{f'}(m)
 =\left(\frac rm\right)^w
 \left(b_f(m)^2-\left(\frac mr\right)^h\bff(m)^2\right).
\]
Thus we should compare $b_f(n)$ with $(n/r)^t\bff(n)$.
Let $\D=q\,d/dq$ and set
\[
 b^*=r^{-t}\D^t\bff.
\]
Then $b^*(n)=(n/r)^t\bff(n)$, $b^*(r)=1$, and
$\bar b^*=\delta^r$. In particular,
\[
 T_f(m)-T_{f'}(m)=(r/m)^w\bigl(b_f(m)^2-b^*(m)^2\bigr).
\]
For an odd prime $p$, define the coefficient operator $\T_{p,w}$ by
\[
 (\T_{p,w}b)_n=b(p^2n)+\left(\frac{\epsilon_w n}{p}\right)p^{w-1}b(n)
                                  +p^{2w-1}b(n/p^2),
\]
with zero at nonintegral or nonpositive indices. By the coefficient
formula \eqref{KZ} and $p^2\equiv1\bmod8$, we have
$\T_{p,w}b_f=a_f(p)b_f$.
In the equation for $b^*$, the first term gains the factor $p^{2t}=p^h$,
while the last term has coefficient $p^{2w-1-2t}=p^h p^{2w'-1}$,
after removing the common factor $(n/r)^t$. The middle term also gains
a factor $p^h$. Consequently,
\begin{equation}\label{inter}
 \T_{p,w}b^*=p^h a_{f'}(p)b^*.
\end{equation}
The eigenvalues in the two equations are therefore
$p^w A_f(p)$ and $p^w A_{f'}(p)$.

By Lemma~\ref{norm}, $b_f$ is holomorphic of weight $w+1/2$ on
$\Gamma_0(64)$ with the corresponding power of the theta multiplier.
Indeed $B,C,J$ are linear combinations of the three theta series
with square dilations $1,4,16$, whose multipliers agree there.

We will divide $b_f-b^*$ by a scalar $\beta$ to study the first nonzero
reduction of the difference. To use the modulo-two Hecke action of
Section 3, we need the reduction of $(b_f-b^*)/\beta$ to lie in $\mathcal F$.
This does not follow directly from Lemma~\ref{norm}, since $b^*$ need
not be modular. The following lemma supplies this step.

\begin{lemma}\label{match}
Let $\beta$ be a nonzero element of the chosen finite extension of $\Q_2$.
If $Q=(b_f-b^*)/\beta$ has integral coefficients, then $\bar Q$ is a
finite $k$-linear combination of odd powers of $\delta$.
\end{lemma}
\begin{proof}
If $\bar Q=0$, there is nothing to prove. Otherwise choose $n$ such
that $Q(n)=[q^n]Q$ is a unit, and replace $\beta$ by
\[
 \beta_0=b_f(n)-b^*(n)=\beta Q(n).
\]
The new quotient differs from $Q$ by multiplication by a unit.
Moreover, $\beta_0$ is the image of an algebraic number under the
chosen embedding. We may therefore use this algebraic number when
forming complex modular forms. Denote the new scalar and quotient
again by $\beta$ and $Q$.

We replace ordinary differentiation by a modular derivative whose
correction term is divisible by an arbitrarily high power of $2$.
Choose $L=2^a$ with $a\ge6$ and $a-3>v(\beta)$. Put $H(z)=\Delta(Lz)$.
For a form $F$ of weight $\kappa$ on $\Gamma_0(L)$ set
\[
 \nabla_\kappa F=\D F-\frac{\kappa}{12}\frac{\D H}{H}F .
\]
Differentiating the modular transformation laws for $F$ and $H$ shows
that the additional terms are proportional to their weights $\kappa$
and $12$. They therefore cancel in this expression. Hence
$\nabla_\kappa F$ has weight $\kappa+2$ with the same multiplier.
The same calculation in cusp coordinates replaces
$H$ by its weight-$12$ transform. Its logarithmic derivative is regular
there, since the expansion is a power of the local parameter times a
unit. Also $H$ has no zeros in the upper half-plane.

Since
\[
 \frac{\D H}{H}=2^a\left(1-24\sum_{n\ge1}\sigma_1(n)q^{2^an}\right),
\]
where $\sigma_1(n)=\sum_{d\mid n}d$, and $v(\kappa/12)\ge-3$ for
$\kappa\in\frac12\Z$, the correction term has coefficients in
$2^{a-3}\OO$ whenever $F$ has integral coefficients.
Starting with $F_0=\bff$, put
$F_{j+1}=\nabla_{w'+1/2+2j}F_j$ for $0\le j<t$.
Since $\D$ preserves this ideal, iterating the modular derivative gives
\[
 F_t\equiv\D^t\bff\pmod{2^{a-3}\OO[[q]]}.
\]
The choice $a-3>v(\beta)$ ensures that the difference vanishes modulo
$\mathfrak p$ after division by $\beta$.
Now $F_t$ has weight $w+1/2$ and the multiplier of $b_f$, since $2t=h$
and the theta multiplier has fourth power one. Hence
\[
 Z=(b_f-r^{-t}F_t)/\beta
\]
is modular, has integral expansion at infinity and satisfies $\bar Z=\bar Q$.

The form $Z$ has the required reduction, but its level is $L$, and its
weight is half-integral. We next construct a form of level $2$ and
integral weight whose reduction determines $\bar Q$.

For even integral weight and trivial character, $U_2$ takes level $2^b$
to level $2^{b-1}$ for $b\ge2$. In fact, write
$U_2F(z)=\frac12\sum_{j=0}^1 F((z+j)/2)$ and
$M_j=\left(\begin{smallmatrix}1&j\\0&2\end{smallmatrix}\right)$.
For $\gamma=\left(\begin{smallmatrix}A&B\\C&D\end{smallmatrix}\right)
\in\Gamma_0(2^{b-1})$ choose $j'\in\{0,1\}$ with $j'\equiv B+j\bmod2$.
Then
\[
 M_j\gamma=
 \begin{pmatrix}A+jC&(B+jD-(A+jC)j')/2\\2C&D-Cj'\end{pmatrix}M_{j'} .
\]
The first matrix on the right belongs to $\Gamma_0(2^b)$ and $j\mapsto j'$
is a permutation. Holomorphy at the cusps follows by factoring each
cusp transform of $M_j$ into a unimodular and an upper triangular matrix.
The coefficient of $q^n$ in $U_2F$ is $[q^{2n}]F$, so integrality is preserved.

Put $e=2^{a-1}$. Since $e$ is divisible by four, raising $Z$ to this
power gives a form of integral weight with trivial character.
In characteristic two, Frobenius gives
\[
 \overline{Z^e}=\sum_{n\ge1}\overline{Q(n)}^{\,e}q^{en}.
\]
Applying $U_2$ exactly $a-1$ times lowers the level to $2$ and changes
$q^{en}$ back to $q^n$. We thus obtain a form of level $2$, trivial
character and weight $K=2^{a-2}(2w+1)$, which is divisible by four,
whose reduction is $\sum_{n\ge1}\overline{Q(n)}^{\,e}q^n$.

To see that this lies in $k[\delta]$, put $B_4=(E_4(z)-E_4(2z))/240$,
where $E_4$ is the normalized Eisenstein series. For odd $n$, its
$n$-th coefficient is $\sigma_3(n)=\sum_{d\mid n}d^3$, which is odd
precisely when $n$ is a square. For $n=2^jm$, with $j\ge1$ and $m$ odd,
the coefficient is $2^{3j}\sigma_3(m)$. Thus $\bar B_4=\delta$.
The forms
$E_4^{K/4-j}B_4^j$, $0\le j\le K/4$, have initial terms $q^j$.
The valence bound at level $2$ is $K/4$, so successive elimination
expresses every form with integral expansion in this basis with integral
coordinates. Since $\bar E_4=1$, the assertion follows. Since $k$ is
finite, $x\mapsto x^e$ is an automorphism of $k$. Applying its inverse
coefficientwise, and using that $\delta$ has coefficients in $\F_2$,
gives $\bar Q\in k[\delta]$. Even powers of $\delta$, including the
constant power, have only even exponents and distinct initial terms.
Since $\bar Q$ has no coefficients at even indices, their coefficients in
this polynomial must vanish. Hence $\bar Q\in\mathcal F$.
\end{proof}

\section{Two ratios and all odd Hecke coefficients}\label{sec:two}
For any odd prime $p$, put
\[
 e_p=a_f(p)-p^h a_{f'}(p)=p^w(A_f(p)-A_{f'}(p)).
\]
Thus
\[
 d_*=\min\{v(e_3),v(e_5)\}=\min_{p=3,5}v(A_f(p)-A_{f'}(p)).
\]
By Hatada's congruence \cite[Theorem 1.4]{R},
$v(a_f(p)-(1+p))\ge3$ for every odd prime $p$, and the same holds for $f'$.
Since $h$ is even, $p^h\equiv1\bmod8$. Hence $d_*\ge3$.
We first show that every coefficient of $b_f-b^*$ has valuation at least $d_*$.

If $Q=(b_f-b^*)/\beta$ has integral coefficients, then subtraction of
\eqref{inter} from the equation for $b_f$ gives
\[
 \T_{p,w}Q=a_f(p)Q+\frac{e_p}{\beta}b^*.
\]
For $p=3,5$ and $v(\beta)\le d_*$, reduction gives
\[
 t_p^2\bar Q=x_p\delta^r,\qquad x_p=\overline{e_p/\beta}.
\]
Indeed $\overline{a_f(p)}=0$ and the reduction of $\T_{p,w}$ is $t_p^2$,
where $(t_p P)_n=P_{pn}+P_{n/p}$. Also $[q^r]\bar Q=0$, since
$b_f(r)=b^*(r)=1$.

Suppose that some coefficient of $b_f-b^*$ has valuation less than $d_*$.
Since the coefficients are integral and the valuation is discrete,
we may choose a nonzero coefficient $\beta$ of minimum valuation.
Then $\bar Q\ne0$, while $v(\beta)<d_*$ implies $x_3=x_5=0$.
By Lemma~\ref{match}, $\bar Q\in\mathcal F$.
The common-kernel calculation of Section 3 shows that a series in this
kernel supported on $r\bmod8$ is a scalar multiple of $\delta^r$.
However, its coefficient at $r$ is zero. This contradicts $\bar Q\ne0$.
Hence every coefficient of $b_f-b^*$ has valuation at least $d_*$.
In particular, if $d_*=+\infty$, then $b_f=b^*$.

Suppose that $d_*<+\infty$, and take $\beta$ to be either $e_3$ or $e_5$,
whichever has valuation $d_*$. Then $(x_3,x_5)\ne(0,0)$.
By the same kernel argument,
\[
 \bar Q=x_3 U_r+x_5 V_r,\qquad U_r=\delta^{r+8},\quad
 V_r=\delta^{r+8}+\delta^{r+16}.
\]
Indeed, by \cite[examples after Theorem 6.1]{NS}, we have
\[
 (U_r,V_r)=
 \begin{cases}
 (m(3,0),m(1,2)),&r=3,\\
 (m(2,1),m(0,3)),&r=5.
 \end{cases}
\]
Lowering the indices twice gives
\[
 t_3^2U_r=t_5^2V_r=\delta^r,\qquad t_5^2U_r=t_3^2V_r=0.
\]
Thus $\bar Q-x_3U_r-x_5V_r$ belongs to the common kernel. Its support
and its vanishing coefficient at $r$ force it to be zero.
By the Frobenius identity,
\[
 \delta^{r+8}=\delta^r\delta(q^8),\qquad
 \delta^{r+16}=\delta^r\delta(q^{16}).
\]
For $m<72$, only the initial terms $q^8$ and $q^{16}$ of the last
two factors contribute. Thus
\[
\begin{aligned}
 {}[q^m]U_r&=[q^{m-8}]\delta^r,\\
 {}[q^m]V_r&=[q^{m-8}]\delta^r+[q^{m-16}]\delta^r.
\end{aligned}
\]
Evaluating at $m_1,m_2$, we obtain
\[
 \begin{pmatrix}
 [q^{m_1}]\bar Q\\
 [q^{m_2}]\bar Q
 \end{pmatrix}
 =N_r\begin{pmatrix}x_3\\x_5\end{pmatrix},
\]
where
\[
 N_3=\begin{pmatrix}1&1\\1&0\end{pmatrix},\qquad
 N_5=\begin{pmatrix}1&1\\0&1\end{pmatrix}.
\]
The choice $m_1=r+8$ gives the first row $(1,1)$.
The second index is chosen so that the coefficients of $\delta^r$
at $m_2$ and $m_2-16$ are both one. This gives $m_2=19$ for $r=3$
and $m_2=29$ for $r=5$.
Both matrices are invertible. Since $(x_3,x_5)\ne(0,0)$,
at least one of $Q(m_1),Q(m_2)$ is a unit. Consequently,
\[
 \min_{i=1,2}v(b_f(m_i)-b^*(m_i))=d_*.
\]
The same equality holds for $d_*=+\infty$ by the coefficientwise bound.
Since $b^*(m_i)$ is a unit and $v(b_f(m_i)-b^*(m_i))\ge d_*\ge3$,
we have
\[
\begin{aligned}
 v(b_f(m_i)+b^*(m_i))
 &=v(2b^*(m_i)+b_f(m_i)-b^*(m_i))\\
 &=1.
\end{aligned}
\]
Factoring the difference of squares in the formula of Section 4 gives
\[
 v(T_f(m_i)-T_{f'}(m_i))=1+v(b_f(m_i)-b^*(m_i)).
\]
The factor $\sqrt{r/m_i}$ is a common $2$-adic unit, so the same
valuation is obtained for the difference of the corresponding $P$-ratios.
Taking the minimum proves the first two equalities in Theorem~\ref{twists}.

For any odd prime $p$, compare the coefficients at $r$ in the two
Hecke equations. Since $r$ is squarefree and $b_f(r)=b^*(r)=1$,
the middle terms agree and the terms at $r/p^2$ vanish. Hence
\[
 e_p=b_f(rp^2)-b^*(rp^2),
\]
The coefficientwise bound proved above gives $v(e_p)\ge d_*$, and
therefore $v(A_f(p)-A_{f'}(p))\ge d_*$ for every odd prime $p$.
All $A_f(n)$ and $A_{f'}(n)$ at odd indices are integral at $2$.
The recurrence
\[
 A_f(p^{j+1})=A_f(p)A_f(p^j)-p^{-1}A_f(p^{j-1}),\qquad j\ge1,
\]
is independent of the weight. Induction and multiplicativity now give
$v(A_f(n)-A_{f'}(n))\ge d_*$ for every positive odd $n$.
Since the minimum defining $d_*$ is attained at $3$ or $5$, this proves
the last equality in Theorem~\ref{twists}.
\section{Recovering the weight and the form}
\begin{proof}[Completion of the proof of Theorem~\ref{twists}]
Suppose that the two ratios coincide.
Then $d_*=+\infty$ by Section~\ref{sec:two}, so $a_f(n)=n^h a_{f'}(n)$
for every positive odd $n$.
We show that $h=0$ and $f=f'$. For a modular form $F$ of level one, write
\[
 F_{\rm odd}(z)=(F(z)-F(z+1/2))/2.
\]
Then $f_{\rm odd}=\D^h f'_{\rm odd}$.
Let $\tau=\left(\begin{smallmatrix}1&1/2\\0&1\end{smallmatrix}\right)$.
For $\gamma=\left(\begin{smallmatrix}a&b\\c&d\end{smallmatrix}\right)
\in\Gamma_0(4)$, we have
\[
 \tau\gamma\tau^{-1}=
 \begin{pmatrix}a+c/2&b+(d-a)/2-c/4\\c&d-c/2\end{pmatrix}
 \in\SL_2(\Z).
\]
Consequently the two odd parts are modular forms on $\Gamma_0(4)$
of their respective weights. Holomorphy at the cusps is preserved under
the rational translation. They are nonzero, since their first Fourier
coefficients are one.

Suppose $h>0$, and put $G=f'_{\rm odd}$ and $k'=2w'$.
For $\gamma\in\Gamma_0(4)$ with bottom row $(c,d)$, write
$X=c/(2\pi i(cz+d))$. The transformation of $\D^jG$ is obtained
from that of $\D^{j-1}G$ by applying the operator
$\D+(k'+2j-2)X$. Since $\D X=-X^2$, induction shows that
$(\D^hG)|_{k'+2h}\gamma$ is a polynomial in $X$, with constant term
$\D^hG$ and leading coefficient $k'(k'+1)\cdots(k'+h-1)G(z)$.
Fix $z$ such that $G(z)\ne0$. Taking
$\gamma=\left(\begin{smallmatrix}1&0\\4n&1\end{smallmatrix}\right)$
gives infinitely many distinct values of $X$. But modularity of
$\D^hG=f_{\rm odd}$ forces the polynomial to equal its constant term
at all these values. This is impossible for a polynomial of positive
degree with nonzero leading coefficient. Hence $h=0$.

Now $w=w'$. Put $F=f-f'$. Since its odd coefficients vanish,
$F(z+1/2)=F(z)$. Together with the inversion law, this gives
\[
 F(\gamma z)=z^{2w}F(z),\qquad
 \gamma=\begin{pmatrix}1/2&-1\\1&0\end{pmatrix}.
\]
The matrix $\gamma$ has determinant one and trace $1/2$, so it fixes a
point $z_0$ in the upper half-plane. Put $\xi=z_0$. Then $\xi$ is an
eigenvalue of $\gamma$, and $\gamma'(z_0)=\xi^{-2}$.
If $F\ne0$, let $j\ge0$ be its order of vanishing at $z_0$.
Comparing leading terms in the transformation law gives
$\xi^{-2j}=\xi^{2w}$. Thus $\xi$ is a root of unity. It follows that
$\xi+\xi^{-1}=\operatorname{tr}\gamma=1/2$ is an algebraic integer,
a contradiction. Hence $F=0$, and $f=f'$.

Let $\sigma:K_f\hookrightarrow\mathbb C$ be an embedding.
The rational structure of level-one forms and their Hecke operators gives
the normalized eigenform $f^\sigma$ obtained by applying $\sigma$ to
the Fourier coefficients of $f$.
We first show that $b_f^\sigma=b_{f^\sigma}$.
The span in Lemma~\ref{norm} is defined over $\Q$, so both series lie in
the same span. They satisfy the same Hecke equations and have coefficient
one at $r$. If their difference were nonzero, division by a coordinate
of minimum valuation in the basis of Lemma~\ref{norm} would give a
nonzero reduction in $\mathcal F$ at a chosen prime above $2$.
This reduction would belong to the common kernel of $t_3^2,t_5^2$,
be supported on $r\bmod8$, and have zero coefficient at $r$.
As in Section 3, this is impossible. Hence $b_f^\sigma=b_{f^\sigma}$.
It follows from \eqref{square} that $\sigma(T_f(m))=T_{f^\sigma}(m)$.
If $\sigma$ fixes $T_f(m_1)$ and $T_f(m_2)$, then the corresponding
$P$-ratios also agree for $f$ and $f^\sigma$. By the determination
assertion already proved, $f^\sigma=f$. Thus $\sigma$ fixes all the
Fourier coefficients of $f$, hence all of $K_f$.
Since $K_f$ is a separable extension of the field generated by the
two normalized ratios, the field-generation assertion follows.
\end{proof}

\section{Ratios with a weight-dependent normalization}
The normalization in $T_f(m)$ is independent of the weight.
We now consider the normalization
\[
 R_f(m;r)=(m/r)^wT_f(m)=b_f(m)^2,
\]
which depends on the weight. When two forms of different weights are
compared, the factor $(m/r)^w$ contributes an additional term.
To account for this term, we use one further index.
Put $m_3=43$ for $r=3$ and $m_3=37$ for $r=5$.
The only positive odd solutions of $a^2+2b^2=43$ and $a^2+4b^2=37$
are $(5,3)$ and $(1,3)$, respectively. Thus $[q^{m_3}]\delta^r=1$,
so $b_f(m_3)$ is a unit and $L_f(m_3)>0$ by \eqref{square}.
For two forms as in Theorem~\ref{twists}, put
\[
 d=\min\{v(a_f(3)-a_{f'}(3)),v(a_f(5)-a_{f'}(5)),v(4h)\}.
\]
We show that
\[
 \min_{1\le i\le3}v(R_f(m_i;r)-R_{f'}(m_i;r))=d+1.
\]
For even $h>0$ and $p=3,5$, the lifting-the-exponent formula gives
\[
 v(p^h-1)=2+v(h)=v(4h).
\]
Since
\[
 a_f(p)-a_{f'}(p)-e_p=(p^h-1)a_{f'}(p)
\]
has valuation at least $v(4h)$ by the integrality of $a_{f'}(p)$, we have
\[
 d=\min\{d_*,v(4h)\}.
\]
The same equality holds for $h=0$.
Take $\beta$ of valuation $d<+\infty$ and put
$\eta=\overline{4h/\beta}$. Since $d\le d_*$, the argument of
Section~\ref{sec:two} gives
$\bar Q=x_3U_r+x_5V_r$, where $Q=(b_f-b^*)/\beta$ and
$x_p=\overline{e_p/\beta}$.
Both $x_p$ vanish if $d<d_*$. At least one of $x_3,x_5,\eta$ is nonzero.
For $m=m_i$, put $u=m/r$. Since $u\equiv1\bmod8$,
\[
 R_f(m;r)-R_{f'}(m;r)
 =u^w\big(T_f(m)-T_{f'}(m)\big)
   +u^{w'}(u^h-1)T_{f'}(m).
\]
After division by $2\beta$, the first term on the right becomes
\[
 Q(m)\frac{b_f(m)+b^*(m)}2.
\]
Its reduction is $[q^m]\bar Q$, since
$(b_f(m)+b^*(m))/2\equiv1\pmod{\mathfrak p}$ by the coefficientwise
bound in Section~\ref{sec:two} and $\overline{b^*(m)}=1$.
For $h>0$, the binomial theorem gives
\[
 \frac{u^h-1}{8h}\equiv\frac{u-1}{8}\pmod2.
\]
Indeed, $u-1$ is divisible by $8$, and
$\binom hj/h=\binom{h-1}{j-1}/j$, so every term with $j\ge2$
is divisible by $2$ after division by $8h$.
Since $u^{w'}T_{f'}(m)$ reduces to one, the second term after division
by $2\beta$ therefore reduces to $\eta\,\overline{(m-r)/8}$.
When $h=0$, this term is zero. Thus the reduction of the difference
divided by $2\beta$ is
\[
 x_3[q^m]U_r+x_5[q^m]V_r+\eta\,\overline{(m-r)/8}.
\]
Evaluating this expression at $m_1,m_2,m_3$ gives a coefficient matrix
whose $i$-th row is
\[
 \left([q^{m_i}]U_r,\,[q^{m_i}]V_r,\,\overline{(m_i-r)/8}\right).
\]
Using the coefficient formulas in Section~\ref{sec:two}, we obtain
\[
 M_3=\begin{pmatrix}1&1&1\\1&0&0\\0&0&1\end{pmatrix},
 \qquad M_5=\begin{pmatrix}1&1&1\\0&1&1\\1&1&0\end{pmatrix}.
\]
Both matrices are invertible. Since $(x_3,x_5,\eta)\ne0$, at least one of
the three differences, after division by $2\beta$, has nonzero reduction.
Hence the asserted minimum valuation is $d+1$.
If $d=+\infty$, then $h=0$ and $d_*=+\infty$, so $f=f'$ by
Theorem~\ref{twists}. At fixed weight, the third term is absent,
and the first two ratios suffice.

\section*{Statements and Declarations}
\noindent\textbf{Competing interests.} The author declares that he has no competing interests.

\section*{AI acknowledgement}
OpenAI's ChatGPT was used for language and LaTeX editing, organization,
exploratory searches, and preliminary suggestions related to mathematical
content. The author independently verified all statements, proofs,
computations, and references and takes full responsibility for the manuscript.

\end{document}